\documentclass{amsart}
\usepackage{amsmath}
\usepackage{amssymb}
\usepackage{booktabs}

\usepackage[linktocpage=true]{hyperref}
\hypersetup{colorlinks,linkcolor=blue,urlcolor=cyan,citecolor=blue,
pdftitle={Universal K-matrices for twisted Yangians},
pdfauthor={Vidas Regelskis}}

\newtheorem{theorem}{Theorem}[section]
\newtheorem{thm}[theorem]{Theorem}
\newtheorem{definition}[theorem]{Definition}
\newtheorem{lemma}[theorem]{Lemma}
\newtheorem{prop}[theorem]{Proposition}

\numberwithin{equation}{section}

\theoremstyle{remark}
\newtheorem{remark}[theorem]{Remark}

\newcommand{\nc}{\newcommand}

\nc{\ot}{\otimes}
\nc{\op}{\oplus}

\nc{\mc}{\mathcal}
\nc{\ms}{\mathsf}
\nc{\mf}{\mathfrak}

\nc{\al}{\alpha}
\nc{\bet}{\beta}
\nc{\eps}{\epsilon}
\nc{\del}{\delta}
\nc{\ga}{\gamma}
\nc{\ka}{\kappa}
\nc{\la}{\lambda}
\nc{\om}{\omega}
\nc{\si}{\sigma}

\nc{\wt}{\widetilde}
\nc{\pd}{\partial}

\nc{\C}{\mathbb{C}}
\nc{\Z}{\mathbb{Z}}

\nc\mfgl{\mathfrak{gl}}
\nc\mfg{\mathfrak{g}}
\nc\mfsl{\mathfrak{sl}}
\nc\mfso{\mathfrak{so}}
\nc\mfsp{\mathfrak{sp}}

\nc{\gp}{\mfg^+}
\nc{\gm}{\mfg^-}
\nc{\zg}{\mf{z}(\gp)}
\nc{\K}{\mc{K}}
\nc{\F}{\mc{F}}
\nc{\RT}{\mc{R}^{\Theta}}
\nc{\B}{\mc{B}}
\nc{\tS}{\wt{S}}

\nc{\equ}[1]{\begin{equation}#1\end{equation}}
\nc{\eqa}[1]{\begin{equation}\begin{alignedat}{50}#1\end{alignedat}\end{equation}}
\nc{\eqg}[1]{\begin{equation}\begin{gathered}#1\end{gathered}\end{equation}}

\nc{\ali}[1]{\begin{alignat}{50}#1\end{alignat}}
\nc{\aln}[1]{\begin{alignat*}{50}#1\end{alignat*}}

\nc{\gat}[1]{\begin{gather}#1\end{gather}}
\nc{\gan}[1]{\begin{gather*}#1\end{gather*}}

\nc{\qu}{\quad}
\nc{\qq}{\qquad}

\DeclareMathOperator{\Ad}{Ad}
\DeclareMathOperator{\ad}{ad}
\DeclareMathOperator{\tr}{tr}
\DeclareMathOperator{\Sym}{Sym}
\DeclareMathOperator{\id}{id}
\DeclareMathOperator{\gr}{gr}
\DeclareMathOperator{\diag}{diag}
\DeclareMathOperator{\End}{End}

\renewcommand{\,}{\kern 0.1em} %
\begin{document}

\title{Universal $K$-matrices for twisted Yangians}

\author{Vidas Regelskis}
\address{Department of Physics, Astronomy and Mathematics, University of Hertfordshire,
Hatfield AL10 9AB, UK and
Institute of Theoretical Physics and Astronomy, Vilnius University, Saul\.etekio av.~3, Vilnius 10257, Lithuania.}
\email{vidas.regelskis@gmail.com}

\subjclass[2020]{Primary 17B37; Secondary 81R50, 16T25.}
\keywords{Yangians, twisted Yangians, reflection equation, universal K-matrix}

\begin{abstract}
Let $\mfg$ be a complex simple Lie algebra with a nontrivial involution $\theta$.
We define the universal $K$-matrix of the corresponding twisted Yangian.
It is a formal series with coefficients in the Yangian $Y(\mfg)$ which intertwines the twisted Yangian with its reflected image and has a prescribed coproduct.
We prove that it exists and is unique for every $\theta$ and every value of the boundary parameter, and that it satisfies a universal reflection equation, a unitarity relation and a crossing relation.
We describe all solutions of the coproduct formula and show that those which are covariant under the shift automorphisms of $Y(\mfg)$ are precisely the universal $K$-matrices.
On every finite-dimensional irreducible $Y(\mfg)$-module the universal $K$-matrix acts by a rational matrix times the asymptotic expansion of a ratio of products of Gamma functions.
We compute this action on the defining module of $\mfsl_2$.
\end{abstract}

\maketitle

\setlength{\medmuskip}{2.0mu plus 1.0mu minus 1.0mu}


\section{Introduction}

Let $Y=Y(\mfg)$ be the Yangian of a complex simple Lie algebra $\mfg$.
Drinfeld's universal $R$-matrix \cite{Dr85} is a series $\mc{R}(s)$ with coefficients in $Y\ot Y$.
It is characterised by two properties: it intertwines the coproduct of $Y$ with the opposite coproduct, both taken after a shift of the spectral parameter in the first factor, and its own coproducts factorise.
These two properties imply the Yang--Baxter equation.
On a tensor product of finite-dimensional irreducible modules $\mc{R}(s)$ acts by a rational matrix times a scalar series.
In this paper we study the corresponding object for the reflection equation.

The reflection equation goes back to \cite{Ch84,Sk88}.
Its solutions, called $K$-matrices, describe the reflection of particles from a boundary.
Many rational $K$-matrices are intertwiners for twisted Yangians, which are coideal subalgebras of Yangians.
Twisted Yangians were introduced in \cite{Ol92}.
In the $J$-presentation, coideal subalgebras for general symmetric pairs were found in \cite{DMS01} and studied in \cite{Ma02,BR17}; see also \cite{MR02,GR16,HL26,Lu26a}.
It is shown in \cite{Go20} that the residual symmetry of a rational $K$-matrix with scalar boundary space, invertible at infinity, is the fixed subalgebra of an involution.
The intertwining property is used to find $K$-matrices on individual modules, but it does not determine their scalar factors.
For the defining modules of the classical Lie algebras, scalar factors were found in \cite{MS03}, as ratios of Gamma functions, from unitarity, Hermitian analyticity, crossing-unitarity and a minimality assumption.

A universal $K$-matrix acts on all modules at once, and its coproduct relates the $K$-matrices on different modules, including their scalar factors.
Related coproduct formulas appear in the theory of cylinder braidings \cite{tDHO98} and in the work on universal solutions of the reflection equation \cite{KSS93,DKM03,Mu07}.
For quantum symmetric pairs, universal $K$-matrices were constructed in \cite{BK19} in finite type, following \cite{BW18} in type A, and in \cite{AV22} for quantum Kac--Moody algebras.
In the quantum affine case, spectral $K$-matrices which are covariant under the grading shifts and satisfy an intertwining relation, a twisted coproduct formula and the reflection equation were obtained in \cite[Thm.~4.2.1]{AV25a}.
For Yangians, the universal $S$-matrix of \cite{Mu07} has its coefficients in a reflection equation algebra, not in $Y(\mfg)$.
For simply-laced $\mfg$, $K$-matrices acting on the cohomology of quiver varieties were constructed in \cite{Li19}; their matrix coefficients, dressed by $R$-matrices, generate a twisted Yangian.
See also \cite{Na25}.
For universal $K$-matrices for comodule algebras see \cite{LBG26}, and for meromorphic abelian $K$-matrices see \cite{ALPV26}.
In this paper we construct universal $K$-matrices for twisted Yangians as series with coefficients in $Y(\mfg)$ and study their action on finite-dimensional modules.

Let $\theta\ne\id$ be an involution of $\mfg$ and let $\mfg=\gp\op\gm$ be its eigenspace decomposition.
The twisted Yangians for the pair $(\mfg,\theta)$ are coideal subalgebras of $Y$ which deform the enveloping algebra of the twisted current algebra
\[
\mfg[t]^\theta = \gp[t^2]\op t\,\gm[t^2] .
\]
Up to shifts, they form a family $\B_\zeta\subset Y$, where the \emph{boundary parameter} $\zeta$ runs through the centre $\zg$~of~$\gp$.
This centre is zero or one-dimensional.
In terms of Drinfeld's generators $x$ and $J(x)$, $x\in\mfg$, the algebra $\B_\zeta$ is generated by $\gp$ and the elements
\[
b_\zeta(y) = J(y)-\tfrac14\,[y,C^+]+[\zeta,y] \qq (y\in\gm) ,
\]
where $C^+$ is the Casimir element of $\gp$ for the Killing form of $\mfg$.
The spectral parameter enters through the shift automorphisms $\tau_s$ of $Y$, given by $\tau_s(x)=x$ and $\tau_s(J(x))=J(x)+s\,x$.
The involution $\theta$ extends to an involution $\Theta$ of $Y$ such that $\Theta(x)=\theta(x)$ and $\Theta(J(x))=-J(\theta(x))$.
It reverses both the coproduct and the shifts: $\Theta\,\tau_s=\tau_{-s}\,\Theta$.

Let $\zeta\in\zg$.
A \emph{universal $K$-matrix} for $(\theta,\zeta)$ is a series $\K(s)\in1+s^{-1}Y[[s^{-1}]]$ such that
\gat{
\K(s)\,\tau_s(b) = \tau_s(\Theta(b))\,\K(s) \qq (b\in\B_\zeta) ,
\tag{K1} \label{K1}\\
\Delta(\K(s)) = (1\ot\K(s))\,\RT(2s)\,(\K(s)\ot1) .
\tag{K2} \label{K2}
}
Here $\Delta$ is the coproduct of $Y$ and $\RT(u)=(\Theta\ot\id)(\mc{R}(-u))$ is the reflected $R$-matrix.
By \eqref{K1}, a universal $K$-matrix acts on finite-dimensional $Y$-modules as an intertwiner for the twisted Yangian which reverses the spectral parameter, see \eqref{KV}.
By \eqref{K2}, reflecting a pair of particles amounts to reflecting the first, letting it pass the second, and reflecting the second.

\begin{thm} \label{T:main1}
For every involution $\theta\ne\id$ of $\mfg$ and every $\zeta\in\zg$ there exists a unique universal $K$-matrix for $(\theta,\zeta)$, which we denote by $\K_\zeta(s)$.
It satisfies the reflection equation
\eqa{
& \mc{R}(s_1-s_2)\,(1\ot\K_\zeta(s_2))\,\RT(s_1+s_2)\,(\K_\zeta(s_1)\ot1) \\
& \qq = (\K_\zeta(s_1)\ot1)\,\RT(s_1+s_2)\,(1\ot\K_\zeta(s_2))\,\mc{R}(s_1-s_2)
\label{RE-intro}
}
and the relations
\equ{
\tau_a(\K_\zeta(s)) = \K_\zeta(s+a) , \qq
\Theta(\K_\zeta(-s))\,\K_\zeta(s) = 1 , \label{props-intro}
}
where $a\in\C$.
In \eqref{RE-intro} we put $s_2=s$ and $s_1=s+w$ and expand first in $s^{-1}$ and then in $w^{-1}$.
\end{thm}

The derivation of \eqref{RE-intro} from \eqref{K2} and the first relation in \eqref{props-intro} follows \cite[Prop.~2.4]{AV22}; for a universal solution for $U_q(\mfsl_2)$ this argument was given in \cite[Sec.~2]{KSS93}.
We also prove a crossing relation, see Proposition~\ref{P:crossing}.
The case $\theta=\id$ is discussed in Remark~\ref{R:id}.

The formula \eqref{K2} does not involve $\zeta$ or the twisted Yangian.
It is a necessary but not a sufficient condition for a series to be a universal $K$-matrix.
By a solution of \eqref{K2} we always mean a series $\F(s)\in1+s^{-1}Y[[s^{-1}]]$ satisfying \eqref{K2} with $\K(s)$ replaced by $\F(s)$.
We call a solution $\F(s)$ \emph{covariant} if $\tau_a(\F(s))=\F(s+a)$ for all $a\in\C$.
The next theorem describes all solutions of \eqref{K2}.
In particular, the intertwining property \eqref{K1} is a consequence of the coproduct formula and covariance.
Let $\tS$ be the antipode of $Y$ composed with the shift which makes it an involution, see \eqref{Stilde}.

\begin{thm} \label{T:main2}
\leavevmode
\begin{enumerate}
\item[(i)] The solutions of \eqref{K2} are precisely the series
\equ{
e^{-x(s)}\,\K_{\zeta(s)}(s)\,e^{-x(s)} , \qq x(s)\in s^{-1}\gm[[s^{-1}]] , \qq \zeta(s)\in\zg[[s^{-1}]] , \label{all-sol}
}
where $\K_{\zeta(s)}(s)$ is obtained from $\K_\zeta(s)$, whose coefficients are polynomials in $\zeta$, by substitution.
The series $x(s)$ and $\zeta(s)$ are uniquely determined by the solution.
\item[(ii)] A solution $\F(s)$ of \eqref{K2} is covariant if and only if $\F(s)=\K_\zeta(s)$ for some $\zeta\in\zg$.
\item[(iii)] A solution $\F(s)$ of \eqref{K2} satisfies $\tS(\F(s))=\F(s)$ if and only if $\F(s)=\K_0(s)$.
\end{enumerate}
\end{thm}

By part (ii), there is a unique covariant solution if $\zg=0$, and a one-parameter family otherwise.
For quantisations of compact symmetric spaces, formal quasi-coactions are classified up to twisting in \cite[Thms.~A and~B]{DCNTY23}: there is one class in the non-Hermitian case, and the generic classes depend on one formal parameter in the Hermitian case.
On the side of subalgebras, the family $\B_\zeta$ was introduced, in this generality, in \cite{HL26}, and it is shown in \cite{Lu26b} that every filtered right coideal subalgebra of $Y(\mfg)$ whose associated graded algebra is $U(\mfg[t]^\theta)$ is of the form $\tau_a(\B_\zeta)$.

\begin{thm} \label{T:main3}
Let $V$ be a finite-dimensional irreducible $Y$-module.
Then $\K_\zeta(s)$ acts on $V$ by $f(s)\,D(s)$, where $D(s)$ is a matrix with entries in $\C(s)$ and $D(\infty)=1$, and where $f(s)\in1+s^{-1}\C[[s^{-1}]]$ is such that $f(s+\frac12)/f(s)$ is a rational function.
The series $f(s)$ is the asymptotic expansion of a ratio of products of Gamma functions.
\end{thm}

The matrices $D(s)$ are rational solutions of the matrix reflection equation.
The analogous result for quantum affine algebras, with trigonometric $K$-matrices, is \cite[Thm.~5.1.2]{AV25a}.
In Section~\ref{sec:defining} we find $D(s)$ for the defining modules of the classical Lie algebras and compare them with the $K$-matrices of \cite{MS03,DMS01,Ma02,GRW17}.

The matrices $D(s)$ are defined up to rational scalar factors.
On a single module the scalar $f(s)$ plays no role in the reflection equation, but it is determined by $\K_\zeta(s)$ once $D(s)$ is chosen.
For $\mfg=\mfsl_2$, $\gp=\C h$ with $h=\diag(1,-1)$, and $\zeta=ch$ with $c\in\C$, we find on the defining module, on which $J(x)=0$, that
\equ{
\K_\zeta(s) \mapsto \frac{\Gamma(2s+4c)\,\Gamma(2s-4c)\,\Gamma(2s+\frac14)\,\Gamma(2s+\frac34)}
{\Gamma(2s)^2\,\Gamma(2s+\frac12+4c)\,\Gamma(2s+\frac12-4c)}
\begin{pmatrix} 1-\frac{2c}s & 0 \\ 0 & 1+\frac{2c}s \end{pmatrix} . \label{sl2-intro}
}
Here the ratio of Gamma functions stands for its asymptotic expansion.
Multiplied by $h$, which implements $\Theta$ on this module, the matrix is the well-known diagonal solution of the reflection equation.
The scalar is not rational for any $c$.
Since $Y$ is defined by means of the Killing form, the usual spectral parameter is $4s$, see \eqref{R00}.

Theorems~\ref{T:main1}--\ref{T:main3} do not follow directly from the quantum affine case by degeneration.
The quantum loop algebra degenerates to the Yangian via the filtration by powers of the evaluation ideal at $z=1$, see \cite[Sec.~6]{GTL13}; for twisted Yangians of split type see \cite{LWZ25}.
The spectral $K$-matrices of \cite{AV25a} are formal Laurent series at $z=0$ which act on finite-dimensional modules.
It is not known in general whether they are meromorphic, see \cite[Sec.~1.3]{ALPV26}, so a limit at $z=1$ needs a separate argument.
By itself it would give neither a series with coefficients in $Y(\mfg)$, nor uniqueness, nor Theorem~\ref{T:main2}.

The proof of existence is an induction on the order in $s^{-1}$.
At each step we first solve \eqref{K2} for the next coefficient, which is determined up to a primitive element.
The obstruction is a $\mfg$-invariant class in the coalgebra cohomology of $Y$.
The construction is compatible with an anti-automorphism of $Y$ obtained from $\tS$, and this forces the class to vanish.
The error in \eqref{K1} is then primitive and defines a $\gp$-equivariant map $\gm\to\mfg$.
By the same symmetry this map is the adjoint action of an element of $\zg$.
Adding this element to the coefficient removes the error.

The elements $\K_\zeta(s)$ describe the reflection from a boundary without internal degrees of freedom.
We do not consider the analogues of the tensor $K$-matrices and braided module categories which are studied for quantum symmetric pairs in \cite{Kol20,AV25b}.

The paper is organised as follows.
In Section~\ref{sec:yangian} we recall the necessary facts on Yangians and twisted Yangians.
In Section~\ref{sec:K} we derive the properties of universal $K$-matrices from the definition.
Theorems~\ref{T:main1} and~\ref{T:main2} are proved in Section~\ref{sec:existence}, and Theorem~\ref{T:main3} and \eqref{sl2-intro} in Section~\ref{sec:modules}.


\section{Preliminaries} \label{sec:yangian}

All series are formal expansions at infinity.
For a vector space $A$ we denote by $A((s^{-1}))$ the space of Laurent series in $s^{-1}$ with coefficients in $A$.


\subsection{Yangians}

Let $\ka$ be the Killing form of $\mfg$.
For dual bases $\{x_i\}$ and $\{x^i\}$ put
\[
\Omega = \sum_i x_i\ot x^i , \qq C = \sum_i x_i\,x^i .
\]
The Casimir element $C$ acts as the identity on the adjoint representation.
The Yangian $Y=Y(\mfg)$ is the unital associative algebra generated by $x$ and $J(x)$, $x\in\mfg$, with $J$ linear, the relations of $U(\mfg)$,
\[
[x,J(y)] = J([x,y]) \qq (x,y\in\mfg)
\]
and Drinfeld's higher relations \cite{Dr85} for the form $\ka$ and deformation parameter $1$.
It is a Hopf algebra with
\eqg{
\Delta(x) = x\ot1+1\ot x , \qq
\Delta(J(x)) = J(x)\ot1+1\ot J(x)+\tfrac12\,[x\ot1,\Omega] ,
\\
\varepsilon(x) = \varepsilon(J(x)) = 0 , \qq S(x) = -x , \qq S(J(x)) = -J(x)+\tfrac14\,x .
\label{Hopf}
}
Let $\Delta^{\rm op}$ be the opposite coproduct, and put $\pd X=\Delta(X)-X\ot1-1\ot X$ so that $\pd C=2\,\Omega$.

For $a\in\C$ the shift $\tau_a$, and the involution $\si$, are defined by
\[
\tau_a(x) = x , \qu \tau_a(J(x)) = J(x)+a\,x , \qq
\si(x) = x , \qu \si(J(x)) = -J(x) .
\]
We use $\tau_s$ also for a formal variable $s$.
Then $\tau_s(X)\in Y[s]$ for $X\in Y$.
Every $\eta\in\operatorname{Aut}(\mfg)$ extends to $Y$ by $\eta(J(x))=J(\eta(x))$.
The \emph{centred antipode} is
\equ{
\tS = S\,\tau_{1/4} . \label{Stilde}
}

\begin{lemma} \label{L:autos}
\leavevmode
\begin{enumerate}
\item[(i)] The maps $\tau_a$ and $\eta$ are Hopf algebra automorphisms.
The map $\si$ is an algebra involution, and
\[
\Delta\,\si = (\si\ot\si)\,\Delta^{\rm op} , \qq \si\,\tau_a\,\si = \tau_{-a} .
\]
\item[(ii)] The map $\tS$ is an involutive algebra anti-automorphism, and
\[
\tS(x) = -x , \qq \tS(J(x)) = -J(x) , \qq \Delta\,\tS = (\tS\ot\tS)\,\Delta^{\rm op} .
\]
\item[(iii)] The maps $\si$, $\tS$ and $\eta$ commute, and $\tS$ and $\eta$ commute with $\tau_a$.
In particular $S^2=\tau_{-1/2}$.
\end{enumerate}
\end{lemma}

\begin{proof}
The assertions on $\tau_a$, $\si$, $\eta$ and $\tS$ follow from the defining relations and \eqref{Hopf}.
The remaining assertions are checked on generators.
\end{proof}

The loop filtration on $Y$ is defined by $\deg x=0$ and $\deg J(x)=1$.
By the Poincar\'e--Birkhoff--Witt theorem \cite[Prop.~2.2]{GRW19}, see also \cite{Le93} for the current presentation, the associated graded Hopf algebra $\gr Y$ is $U(\mfg[t])$.
The symbols of $x$ and $J(x)$ are $x$ and $xt$.
The adjoint action of $\mfg$ on $Y$ is locally finite, since $Y$ is spanned by products of elements of $\mfg$ and $J(\mfg)$.
Hence $Y$ is a direct sum of finite-dimensional irreducible $\mfg$-modules.

An element $X\in Y$ is called \emph{primitive} if $\pd X=0$.
The coproduct formula \eqref{K2} determines each coefficient of $\K(s)$ from the previous ones only up to a primitive element.
The next lemma describes this freedom.
It~is~used in the proofs of uniqueness and existence.

\begin{lemma}[{\cite[Lem.~B.1]{GTLW21}}] \label{L:primitive}
If $X\in Y$ and $\pd X=0$, then $X\in\mfg$.
\end{lemma}


\subsection{The universal \texorpdfstring{$R$}{R}-matrix}

By \cite[Thm.~3]{Dr85} there is a unique series $\mc{R}(s)\in1+s^{-1}(Y\ot Y)[[s^{-1}]]$ such that
\gat{
(\tau_s\ot\id)\,\Delta^{\rm op}(a)\cdot\mc{R}(s)
= \mc{R}(s)\cdot(\tau_s\ot\id)\,\Delta(a) \qq (a\in Y) ,
\tag{R1}\label{R1}\\
(\Delta\ot\id)\,\mc{R}(s) = \mc{R}_{13}(s)\,\mc{R}_{23}(s) , \qq
(\id\ot\Delta)\,\mc{R}(s) = \mc{R}_{13}(s)\,\mc{R}_{12}(s) .
\tag{R2}\label{R2}
}
In terms of the series $R_{\rm Dr}(s)$ of \cite{Dr85}, where the shift is in the second factor, we have $\mc{R}(s)=R_{\rm Dr}(-s)^{-1}$; see \cite[Thm.~1.1 and footnote~1]{GTLW21}.

\begin{lemma} \label{L:R}
Let $a,b\in\C$ and $\eta\in\operatorname{Aut}(\mfg)$.
Then
\gan{
\mc{R}(s) = 1+\Omega\,s^{-1}+O(s^{-2}) , \qq
(\varepsilon\ot\id)\,\mc{R}(s) = (\id\ot\varepsilon)\,\mc{R}(s) = 1 , \\
(\tau_a\ot\tau_b)\,\mc{R}(s) = \mc{R}(s+a-b) , \qq
(S\ot\id)\,\mc{R}(s) = \mc{R}(s)^{-1} = \mc{R}_{21}(-s) , \\
(\eta\ot\eta)\,\mc{R}(s) = \mc{R}(s) , \qq
(\si\ot\si)\,\mc{R}(s) = \mc{R}_{21}(s) , \qq
(\tS\ot\tS)\,\mc{R}(s) = \mc{R}(s) .
}
\end{lemma}

\begin{proof}
The relations with $\varepsilon$ and $S$ follow from \eqref{R2} as in \cite[Thm.~VIII.2.4]{Kas95}.
The first coefficient, translation and unitarity are given in \cite[Thm.~1.1]{GTLW21}.
By Lemma~\ref{L:autos}, the series $(\eta\ot\eta)\mc{R}(s)$ and $\big((\si\ot\si)\mc{R}(-s)\big)^{-1}$ satisfy \eqref{R1} and \eqref{R2}.
Hence both are equal to $\mc{R}(s)$, and the relation for $\si$ follows by unitarity.
Finally, $(S\ot S)\mc{R}(s)=\mc{R}(s)$ and $S=\tS\,\tau_{-1/4}$ give the last relation.
\end{proof}


\subsection{Symmetric pairs and twisted Yangians} \label{sec:pairs}

Let $\theta\ne\id$ be an involutive automorphism of $\mfg$ and let
\[
\gp = \{x\in\mfg:\theta(x) = x\} , \qq \gm = \{x\in\mfg:\theta(x) = -x\} .
\]
These subspaces are orthogonal for $\ka$.
We have $[\gp,\gm]\subseteq\gm$ and $[\gm,\gm]=\gp$, because $[\gm,\gm]\op\gm$ is a nonzero ideal of $\mfg$.
Let $\Omega^\pm$ be the components of $\Omega$ in $\mfg^\pm\ot\mfg^\pm$, and let $C^+$ be the image of $\Omega^+$ under multiplication.
Thus
\[
\Omega = \Omega^++\Omega^- , \qq (\theta\ot\id)\,\Omega = \Omega^+-\Omega^- , \qq
\pd C^+ = 2\,\Omega^+ ,
\]
and $C^+$ commutes with $\gp$.

Denote by $\zg$ the centre of $\gp$.
It is zero or one-dimensional, see Lemma~\ref{L:grading} below.
It is nonzero for the symmetric pairs of types AIII, CI, DIII, EIII, EVII and for the pairs $(\mfso_N,\mfso_2\op\mfso_{N-2})$; see \cite[Ch.~X]{He78}.

We now introduce the twisted Yangians.
Set
\equ{
\Theta = \theta\,\si , \qq \Theta(x) = \theta(x) , \qq \Theta(J(x)) = -J(\theta(x)) . \label{Theta}
}
By Lemma~\ref{L:autos}, $\Theta$ is an algebra involution of $Y$ commuting with $\tS$, and
\equ{
\Delta\,\Theta = (\Theta\ot\Theta)\,\Delta^{\rm op} , \qq \Theta\,\tau_a = \tau_{-a}\,\Theta . \label{Theta-rel}
}

\begin{definition} \label{D:coideal}
Let $\zeta\in\zg$.
The \emph{twisted Yangian} $\B_\zeta$ is the subalgebra of $Y$ generated by $\gp$ and the elements
\equ{
b_\zeta(y) = J(y)-\tfrac14\,[y,C^+]+[\zeta,y] \qq (y\in\gm) . \label{b}
}
\end{definition}

The term $-\frac14\,[y,C^+]$ is chosen so that $\B_\zeta$ is a coideal subalgebra, see Lemma~\ref{L:coideal}.
Put $\bar b_\zeta(y)=\Theta(b_\zeta(y))$.
Then
\equ{
\bar b_\zeta(y) = J(y)+\tfrac14\,[y,C^+]-[\zeta,y] , \qq
\tS(b_\zeta(y)) = -\bar b_{-\zeta}(y) , \qq
\tau_s(b_\zeta(y)) = b_\zeta(y)+s\,y . \label{b-rel}
}

\begin{lemma} \label{L:coideal}
For $y\in\gm$ put $\om_y=[1\ot y,\Omega^+]\in\gp\ot\gm$.
Then
\eqa{
\Delta(b_\zeta(y)) &= b_\zeta(y)\ot1+1\ot b_\zeta(y)-\om_y , \\
\Delta(\bar b_\zeta(y)) &= \bar b_\zeta(y)\ot1+1\ot\bar b_\zeta(y)+(\om_y)_{21} . \label{cop-b}
}
In particular $\Delta(\B_\zeta)\subset\B_\zeta\ot Y$ and $\Delta(\Theta(\B_\zeta))\subset Y\ot\Theta(\B_\zeta)$.
\end{lemma}

\begin{proof}
We have $\pd J(y)=\frac12[y\ot1,\Omega]$ and $\pd[y,C^+]=2\,[y\ot1+1\ot y,\Omega^+]$.
Therefore
\[
\pd b_\zeta(y) = \tfrac12\,[y\ot1,\Omega^-]-\tfrac12\,[1\ot y,\Omega^+] .
\]
The component of $[y\ot1+1\ot y,\Omega]=0$ in $\gp\ot\gm$ gives $[y\ot1,\Omega^-]=-[1\ot y,\Omega^+]$.
This proves the first formula.
Apply $\Theta$ and \eqref{Theta-rel} to obtain the second.
\end{proof}

Thus $\B_\zeta$ is a right coideal subalgebra and $\Theta(\B_\zeta)$ is a left coideal subalgebra of $Y$.
If $M$ is a $\B_\zeta$-module and $V$ is a $Y$-module, then $M\ot V$ is a $\B_\zeta$-module.
The elements \eqref{b} for $\zeta=0$ go back to \cite{DMS01}, and for arbitrary $\zeta$ they were introduced, in this generality, in \cite[Def.~2.8]{HL26}.

\begin{remark} \label{R:flat}
By \cite[Thm.~A and Rem.~2.9]{Lu26b}, the algebra $\B_\zeta$ is a flat deformation of $U(\mfg[t]^\theta)$ for every $\zeta$, and there is an algebra isomorphism $\B_0\to\B_\zeta$ which maps $x\in\gp$ to $x+\ka(\zeta,x)$ and $b_0(y)$ to $b_\zeta(y)$ for $y\in\gm$.
Thus $\zeta$ parametrises embeddings of the same algebra into $Y$.
For $\operatorname{rank}\mfg\ge2$, the twisted Yangian is realised in \cite[Thm.~5.5]{BR17} as the left coideal subalgebra $\tS(\B_0)$.
\end{remark}

The next lemma collects the properties of the reflected $R$-matrix.
In the expression in \eqref{RT4}, conjugation by $\RT(2s)$ replaces the term $-\om_y$ of the first coproduct in \eqref{cop-b} by the term $(\om_y)_{21}$ of the second.
This relation is used in the existence proof.

\begin{lemma} \label{L:RT}
The reflected $R$-matrix $\RT(u)=(\Theta\ot\id)(\mc{R}(-u))$ satisfies
\gat{
\RT(u) = 1-u^{-1}(\Omega^+-\Omega^-)+O(u^{-2}) , \qq
\RT(u)_{21} = \RT(u) , \qq (\tS\ot\tS)\,\RT(u) = \RT(u) , \label{RT1} \\
(\tau_a\ot\id)\,\RT(u) = (\id\ot\tau_a)\,\RT(u) = \RT(u+a) , \label{RT2} \\
(\Delta\ot\id)\,\RT(u) = \RT_{23}(u)\,\RT_{13}(u) , \qq
(\id\ot\Delta)\,\RT(u) = \RT_{13}(u)\,\RT_{12}(u) . \label{RT3}
}
It commutes with $\Delta(x)$ for $x\in\gp$, and for $y\in\gm$
\eqa{
& \RT(2s)\,\big(\bar b_\zeta(y)\ot1+1\ot b_\zeta(y)+s\,\Delta(y)-\om_y\big) \\
& \qq = \big(\bar b_\zeta(y)\ot1+1\ot b_\zeta(y)+s\,\Delta(y)+(\om_y)_{21}\big)\,\RT(2s) . \label{RT4}
}
\end{lemma}

\begin{proof}
By Lemma~\ref{L:R}, $(\Theta\ot\Theta)\mc{R}(u)=\mc{R}_{21}(u)$.
Hence
\[
\RT(u)_{21} = (\id\ot\Theta)\,\mc{R}_{21}(-u) = (\Theta\ot\id)\,\mc{R}(-u) = \RT(u) .
\]
The other relations \eqref{RT1}--\eqref{RT3} follow from Lemma~\ref{L:R}, \eqref{R2} and \eqref{Theta-rel}.
Now apply $\Theta\ot\id$ to \eqref{R1} with $s$ replaced by $-2s$.
For $a=x\in\gp$ this shows that $\RT(2s)$ commutes with $\Delta(x)$.
For $a=b_\zeta(y)+s\,y$ use \eqref{cop-b} and
\[
\Theta\,\tau_{-2s}(b_\zeta(y)+s\,y) = \Theta(b_\zeta(y)-s\,y) = \bar b_\zeta(y)+s\,y .
\]
Since $\Theta$ fixes $\gp$ and acts by $-1$ on $\gm$, we obtain \eqref{RT4}.
\end{proof}


\section{Universal \texorpdfstring{$K$}{K}-matrices} \label{sec:K}

In this section we define universal $K$-matrices and derive their properties from the definition.
Existence is proved in Section~\ref{sec:existence}.


\subsection{Definition and uniqueness} \label{sec:Kdef}

\begin{definition} \label{D:K}
Let $\theta\ne\id$ be an involution of $\mfg$ and let $\zeta\in\zg$.
A \emph{universal $K$-matrix} for $(\theta,\zeta)$ is a series
\[
\K(s) = 1+\sum_{m\ge1}\K^{(m)}\,s^{-m}\in1+s^{-1}Y[[s^{-1}]]
\]
satisfying \eqref{K1} in $Y((s^{-1}))$ and \eqref{K2} in $(Y\ot Y)[[s^{-1}]]$.
\end{definition}

Condition \eqref{K1} says that conjugation by $\K(s)$ maps the right coideal subalgebra $\tau_s(\B_\zeta)$ onto the left coideal subalgebra $\tau_s(\Theta(\B_\zeta))$.
For a $Y$-module $(V,\rho_V)$ with $\rho_V:Y\to\End(V)$, let $V(a)$ and $V^\Theta$ be the same space with the actions $\rho_V\,\tau_a$ and $\rho_V\,\Theta$, and set $K_V(s)=\rho_V(\K(s))$.
By \eqref{Theta-rel}, for finite-dimensional $V$ condition \eqref{K1} means that $K_V(s)$ is an isomorphism of $\B_\zeta$-modules
\equ{
K_V(s) : V(s) \longrightarrow V^\Theta(-s) \label{KV}
}
over $\C((s^{-1}))$.
Condition \eqref{K2} for a pair of $Y$-modules $(V,\rho_V)$ and $(W,\rho_W)$ says that
\equ{
K_{V\ot W}(s) = (1\ot K_W(s))\,(\rho_V\ot\rho_W)(\RT(2s))\,(K_V(s)\ot1) . \label{KVW}
}
Homomorphisms of $Y$-modules commute with the operators $K_V(s)$.
Hence these operators restrict to submodules and descend to quotients.

\begin{prop} \label{P:recursion}
A series $\K(s)\in1+s^{-1}Y[[s^{-1}]]$ satisfies \eqref{K1} if and only if its coefficients commute with $\gp$ and, with $\K^{(0)}=1$,
\equ{
[\K^{(m)},y] = \bar b_\zeta(y)\,\K^{(m-1)}-\K^{(m-1)}\,b_\zeta(y) \qq (m\ge1,\ y\in\gm) . \label{recursion}
}
\end{prop}

\begin{proof}
It is enough to impose \eqref{K1} on the generators of $\B_\zeta$.
By \eqref{b-rel}, for $b=b_\zeta(y)$ it reads
\equ{
(\bar b_\zeta(y)+s\,y)\,\K(s) = \K(s)\,(b_\zeta(y)+s\,y) . \label{K1y}
}
Then take the coefficient of $s^{1-m}$.
\end{proof}

\begin{prop} \label{P:unique}
For given $(\theta,\zeta)$ there is at most one universal $K$-matrix.
\end{prop}

\begin{proof}
Suppose that $\K(s)$ and $\K'(s)$ are different universal $K$-matrices for $(\theta,\zeta)$.
Let $p$ be the smallest index with $\K^{(p)}\ne{\K'}^{(p)}$ and put $X=\K^{(p)}-{\K'}^{(p)}$.
By Proposition~\ref{P:recursion}, $X$ commutes with $\gp$ and $\gm$.
The coefficient of $s^{-p}$ in \eqref{K2} gives $\pd X=0$.
By Lemma~\ref{L:primitive}, $X$ is a central element of $\mfg$.
Hence $X=0$, a contradiction.
\end{proof}


\subsection{Properties} \label{sec:props}

By Proposition~\ref{P:unique}, a universal $K$-matrix for $(\theta,\zeta)$ is unique if it exists.
We denote it by $\K_\zeta(s)$.
Its existence is proved in Theorem~\ref{T:exist}.

\begin{prop} \label{P:props}
Let $\K_\zeta(s)$ be a universal $K$-matrix for $(\theta,\zeta)$.
Then
\ali{
& \varepsilon(\K_\zeta(s)) = 1 , \qq \K^{(1)} = \tfrac14\,C-\tfrac12\,C^+-2\,\zeta , \label{K-first}\\
& \tau_a(\K_\zeta(s)) = \K_\zeta(s+a) , \label{K-trans}\\
& \Theta(\K_\zeta(-s))\,\K_\zeta(s) = 1 . \label{K-unit}
}
Moreover, $\tS(\K_\zeta(s))$ is a universal $K$-matrix for $(\theta,-\zeta)$.
In particular, $\tS(\K_0(s))=\K_0(s)$.
For $\eta\in\operatorname{Aut}(\mfg)$ the series $\eta(\K_\zeta(s))$ is a universal $K$-matrix for $(\eta\,\theta\,\eta^{-1},\eta(\zeta))$.
\end{prop}

\begin{proof}
Apply $\varepsilon\ot\id$ to \eqref{K2}.
This gives $\K_\zeta(s)=\K_\zeta(s)\,\varepsilon(\K_\zeta(s))$, and $\K_\zeta(s)$ is invertible.
The element $A=\frac14C-\frac12C^+-2\,\zeta$ commutes with $\gp$, and
\[
[A,y] = \tfrac12\,[y,C^+]-2\,[\zeta,y] = \bar b_\zeta(y)-b_\zeta(y) , \qq
\pd A = \tfrac12\,(\Omega^--\Omega^+) .
\]
Hence $\K^{(1)}-A$ is primitive and commutes with $\mfg$, so it is zero.

For the remaining relations we verify \eqref{K1} and \eqref{K2} for a transformed series and use Proposition~\ref{P:unique}.
The series $\tau_a(\K_\zeta(s-a))$ satisfies \eqref{K1} since $\tau_a\,\tau_{s-a}=\tau_s$, and \eqref{K2} by \eqref{RT2}.
This proves \eqref{K-trans}.
Put $X(s)=\Theta(\K_\zeta(-s))$.
Apply $\Theta$ to \eqref{K1} with $s$ replaced by $-s$, and $\Theta\ot\Theta$ to \eqref{K2} with $s$ replaced by $-s$.
By \eqref{Theta-rel},
\[
X(s)\,\tau_s(\Theta(b)) = \tau_s(b)\,X(s) \quad\text{and}\quad
\Delta(X(s)) = (X(s)\ot1)\,(\Theta\ot\Theta)(\RT(-2s))\,(1\ot X(s)) .
\]
By Lemma~\ref{L:R},
\[
(\Theta\ot\Theta)(\RT(-2s)) = (\id\ot\Theta)(\mc{R}(2s)) = (\Theta\ot\id)(\mc{R}_{21}(2s)) = \RT(2s)^{-1} .
\]
Hence $X(s)^{-1}$ satisfies \eqref{K1} and \eqref{K2}.
This proves \eqref{K-unit}.

Apply $\tS$ to \eqref{K1y}.
By \eqref{b-rel} we obtain the same relation for $\tS(\K_\zeta(s))$ and $-\zeta$.
Apply $\tS\ot\tS$ to \eqref{K2} and exchange the tensor factors.
By \eqref{RT1} we obtain \eqref{K2} for $\tS(\K_\zeta(s))$.
For $\zeta=0$ this gives $\tS(\K_0(s))=\K_0(s)$ by Proposition~\ref{P:unique}.
The last assertion holds because $\eta$ is a Hopf algebra automorphism which commutes with $\si$ and $\tau_a$ and preserves $\ka$ and $\mc{R}(s)$.
\end{proof}

The next relation is a universal form of the crossing symmetry of boundary scattering matrices \cite{GZ94}.
It is the main tool in the proof of Theorem~\ref{T:scalar} on scalar factors.
The coefficients of the series $\RT(u)$ are finite sums of elements $a\ot b$.
We write $\RT(u)=\sum_i a_i(u)\ot b_i(u)$ and understand such sums coefficientwise.

\begin{prop} \label{P:crossing}
Let $\K_\zeta(s)$ be a universal $K$-matrix for $(\theta,\zeta)$ and let $\K_{-\zeta}(s)=\tS(\K_\zeta(s))$.
Then
\equ{
\sum_i S(a_i(2s))\,\K_\zeta(s)\,b_i(2s) = \K_{-\zeta}(s-\tfrac14)^{-1} = \Theta\big(\K_{-\zeta}(\tfrac14-s)\big) . \label{crossing}
}
\end{prop}

\begin{proof}
Let $m$ be the multiplication of $Y$.
Then $m\,(S\ot\id)\,\Delta(X)=\varepsilon(X)$ for $X\in Y$.
By \eqref{K2},
\[
\Delta(\K_\zeta(s)) = \sum_i a_i(2s)\,\K_\zeta(s)\ot\K_\zeta(s)\,b_i(2s) .
\]
Since $S$ is an anti-automorphism and $\varepsilon(\K_\zeta(s))=1$, this gives
\[
S(\K_\zeta(s))\,\sum_i S(a_i(2s))\,\K_\zeta(s)\,b_i(2s) = 1 .
\]
By \eqref{K-trans} and Proposition~\ref{P:props}, $S(\K_\zeta(s))=\tS\,\tau_{-1/4}(\K_\zeta(s))=\K_{-\zeta}(s-\frac14)$.
This proves the first equality, and \eqref{K-unit} gives the second.
\end{proof}


\subsection{The reflection equation} \label{sec:RE}

\begin{thm} \label{T:RE}
Let $\K_\zeta(s)$ be a universal $K$-matrix for $(\theta,\zeta)$, let $w$ be a formal variable, and put $s_1=s+w$ and $s_2=s$.
Then
\eqa{
& \mc{R}(s_1-s_2)\,(1\ot\K_\zeta(s_2))\,\RT(s_1+s_2)\,(\K_\zeta(s_1)\ot1) \\
& \qq = (\K_\zeta(s_1)\ot1)\,\RT(s_1+s_2)\,(1\ot\K_\zeta(s_2))\,\mc{R}(s_1-s_2) \label{RE}
}
in $(Y\ot Y)((w^{-1}))[[s^{-1}]]$, where $\K_\zeta(s_1)$ and $\RT(s_1+s_2)$ are expanded in powers of $s^{-1}$.
\end{thm}

\begin{proof}
Relation \eqref{K-trans} holds for all $a\in\C$, and the coefficients of both sides are polynomials in $a$.
Hence it holds with $a$ replaced by $w$.
The same applies to \eqref{RT2}.
Apply $\tau_w\ot\id$ to \eqref{K2}.
This gives
\[
(\tau_w\ot\id)\,\Delta(\K_\zeta(s)) = (1\ot\K_\zeta(s_2))\,\RT(s_1+s_2)\,(\K_\zeta(s_1)\ot1) .
\]
Next, apply $\id\ot\tau_w$ to \eqref{K2} and exchange the tensor factors.
Since $\RT(u)_{21}=\RT(u)$, we obtain
\[
(\tau_w\ot\id)\,\Delta^{\rm op}(\K_\zeta(s)) = (\K_\zeta(s_1)\ot1)\,\RT(s_1+s_2)\,(1\ot\K_\zeta(s_2)) .
\]
The theorem follows from \eqref{R1} with $s$ replaced by $w$, applied to the coefficients of $\K_\zeta(s)$.
\end{proof}

At each order in $s^{-1}$ both sides of \eqref{RE} are products of polynomials in $w$ and series in $w^{-1}$, so all products are defined.
On finite-dimensional modules $V$ and $W$ the theorem gives a matrix reflection equation for $K_V(s_1)$ and $K_W(s_2)$.
The proof uses \eqref{K2} and \eqref{K-trans}, but not \eqref{K1}.


\section{Existence and characterisation} \label{sec:existence}

In this section we construct the coefficients of $\K_\zeta(s)$ one by one.
Suppose that $\K^{(1)},\dots,\K^{(p-1)}$ are known.
Then \eqref{K2} prescribes $\pd\K^{(p)}$, and \eqref{recursion} prescribes the commutators of $\K^{(p)}$ with $\gm$.
At each step we first solve the equation for the coproduct and then correct the solution so that it also satisfies \eqref{recursion}.
Theorem~\ref{T:main2} is proved in the last subsection.


\subsection{The equation for the coproduct}

The construction uses a symmetry of $\K_\zeta(s)$.
By Proposition~\ref{P:props}, $\tS$ maps $\K_\zeta(s)$ to a universal $K$-matrix for $-\zeta$.
We compose $\tS$ with an automorphism $\ga$ of $\mfg$ which commutes with $\theta$ and maps $\zeta$ to $-\zeta$.
Part (ii) of the next lemma provides $\ga$ and also a property which is needed for the correction.

\begin{lemma} \label{L:grading}
\leavevmode
\begin{enumerate}
\item[(i)] If $\zg\ne0$, then $\zg=\C\zeta$ for an element $\zeta$ such that $\ad\zeta$ has eigenvalues $1$ and $-1$ on $\gm$.
The eigenspaces $\mfg_1$ and $\mfg_{-1}$ are irreducible $\gp$-modules.
\item[(ii)] For every $\zeta\in\zg$ there is an automorphism $\ga$ of $\mfg$ such that
\equ{
\ga^2 = \id , \qq \ga\,\theta = \theta\,\ga , \qq \ga(\zeta) = -\zeta , \label{symmetry}
}
and such that every $\gp$-equivariant linear map $\psi:\gm\to\mfg$ with $\psi\,\ga=-\ga\,\psi$ is of the form $\psi(y)=[z,y]$ for some $z\in\zg$ with $\ga(z)=-z$.
\end{enumerate}
\end{lemma}

\begin{proof}
(i) Choose a $\theta$-stable compact real form of $\mfg$ and let $\mf{k}_0\op\mf{p}_0$ be its decomposition into eigenspaces~of~$\theta$.
The $\mf{k}_0$-module $\mf{p}_0$ is irreducible.
Indeed, let $\mf{p}_0=P\op Q$ be an orthogonal decomposition into nonzero submodules.
Then $[P,Q]\subseteq\mf{k}_0$ is orthogonal to $\mf{k}_0$, so $[P,Q]=0$ and $P+[P,P]$ is a nonzero proper ideal, a contradiction.
Let $Z\ne0$ be a central element of $\mf{k}_0$.
The operator $\ad Z$ on $\mf{p}_0$ is skew-symmetric, nonzero and commutes with $\mf{k}_0$.
Hence $(\ad Z)^2=-a^2$ on $\mf{p}_0$ for some $a>0$, and we put $\zeta=Z/(ia)$.
Complex conjugation exchanges $\mfg_1$ and $\mfg_{-1}$.
If $W$ is a proper nonzero submodule of $\mfg_{\pm1}$, then the sum of $W$ and its conjugate is the complexification of a proper nonzero submodule of $\mf{p}_0$, which is impossible.
Finally, an element of $\zg$ acts on $\mfg_1$ by a scalar and on $\mfg_{-1}$ by the opposite scalar, since $\ka$ pairs these spaces.
Hence it is a multiple of $\zeta$.

(ii) If $\zeta=0$, take $\ga=\id$. Then $\psi=-\psi$, and $\psi=0$. Let $\zeta\ne0$.
By (i), the centraliser of $\zeta$ in $\mfg$ is $\gp$, so a Cartan subalgebra of $\mfg$ containing $\zeta$ lies in $\gp$.
Let $\ga$ be a Chevalley involution which acts by $-1$ on this subalgebra.
Then $\ga(\zeta)=-\zeta$, so $\ga$ preserves $\gp$ and exchanges $\mfg_1$ and $\mfg_{-1}$.
This gives \eqref{symmetry}. The map $\psi$ commutes with $\ad\zeta$.
By Schur's lemma, it acts on $\mfg_1$ and $\mfg_{-1}$ by scalars, and these are opposite by the relation $\psi\,\ga=-\ga\,\psi$.
Hence $\psi$ is a multiple of $\ad\zeta$.
\end{proof}

Fix $\zeta\in\zg$ and let $\ga$ be the automorphism of Lemma~\ref{L:grading}(ii).
By Propositions~\ref{P:props} and~\ref{P:unique}, a universal $K$-matrix for $(\theta,\zeta)$ satisfies
\equ{
\tS\,\ga\,(\K_\zeta(s)) = \K_\zeta(s) . \label{K-sym}
}
We therefore construct coefficients which are fixed by $\tS\,\ga$.
Let $I=\ker\varepsilon$ and set
\[
\Phi = \tS\,\ga , \qq \vartheta(T) = (\Phi\ot\Phi)(T_{21}) \qq (T\in Y\ot Y) .
\]
Both maps are involutive anti-automorphisms, and $\pd\,\Phi=\vartheta\,\pd$.
For $x\in\mfg$ we have $\Phi(x)=-\ga(x)$.
Hence
\equ{
\Phi([x,X]) = [\ga(x),\Phi(X)] , \qq \vartheta([\Delta(x),T]) = [\Delta(\ga(x)),\vartheta(T)] . \label{Phi-ad}
}
An element $T\in I\ot I$ is called a \emph{cocycle} if $(\pd\ot\id)\,T=(\id\ot\pd)\,T$.
By coassociativity, $\pd X$ is a cocycle for every $X\in I$.

\begin{lemma} \label{L:correction}
Let $T$ be a cocycle which commutes with $\Delta(\mfg)$ and satisfies $\vartheta(T)=T$.
Then $T=\pd Z$ for some $Z\in I$.
\end{lemma}

\begin{proof}
The idea is that the only possible obstruction is the antisymmetric part of an invariant tensor, and this part changes sign under $\vartheta$.
We show that the symbol of $T$ is a coboundary in $\gr Y$ and use induction on the loop degree.
Let $T\ne0$ have loop degree $r$ and let $T_r$ be its symbol.
It is a cocycle in $U(\mf{l})\ot U(\mf{l})$, where $\mf{l}=\mfg[t]$.
By symmetrisation, $U(\mf{l})$ is isomorphic as a coalgebra to the symmetric algebra $\Sym(\mf{l})$.
Regard elements of $\Sym(\mf{l})$ and $\Sym(\mf{l})\ot\Sym(\mf{l})$ as polynomials in one and in two variables from the dual space of $\mf{l}$, so that $\Delta$ maps $Q(\la)$ to $Q(\la+\mu)$.
The cocycle condition for a polynomial $P(\la,\mu)$ is
\equ{
P(\la,\mu)+P(\la+\mu,\nu) = P(\mu,\nu)+P(\la,\mu+\nu) . \label{cocycle}
}
Let $P(\la,\mu)$ be a homogeneous component of $T_r$ of total polynomial degree $n\ge2$.
Combine \eqref{cocycle} for the triples $(\la,\mu,\nu)$, $(\nu,\la,\mu)$ and $(\la,\nu,\mu)$.
This shows that $P(\la,\mu)-P(\mu,\la)$ is additive in $\la$ and, by antisymmetry, in $\mu$.
Hence $P(\la,\mu)$ is symmetric if $n>2$. If $P(\la,\mu)$ is symmetric, put $Q(\la)=P(\la,\la)$.
Then \eqref{cocycle} implies
\equ{
Q(\la+\mu)-Q(\la)-Q(\mu) = P(2\la,2\mu)-2\,P(\la,\mu) = (2^n-2)\,P(\la,\mu) . \label{symmetric}
}
Indeed, \eqref{cocycle} defines a commutative group law $(a,\la)(b,\mu)=(a+b+P(\la,\mu),\la+\mu)$, and \eqref{symmetric} expresses the fact that squaring is a homomorphism.
So every symmetric component is a coboundary.
It remains to show that the component $T_r'\in\mf{l}\ot\mf{l}$ of degree two is symmetric.

The space of $\mfg$-invariants in $\mfg\,t^a\ot\mfg\,t^b$ is spanned by $\Omega\,(t^a\ot t^b)$, because $\mfg$ is simple.
Therefore $T'_r=\sum_{a+b=r}c_{ab}\,\Omega\,(t^a\ot t^b)$.
On $\mf{l}$ the symbol of $\Phi$ acts as $-\ga$, and $\ga\ot\ga$ fixes $\Omega$.
So $\vartheta(T)=T$ implies $c_{ab}=c_{ba}$, and $T_r'$ is symmetric.

Thus there is an element $Z_r\in I$ of loop degree at most $r$ such that $T-\pd Z_r$ has loop degree less than~$r$.
The projections of $Y$ and $Y\ot Y$ onto their subspaces of $\mfg$-invariants commute with the $\mfg$-equivariant map~$\pd$.
They preserve the filtrations and commute with $\Phi$ and $\vartheta$ by \eqref{Phi-ad}.
So we may replace $Z_r$ first by its projection and then by $\frac12(Z_r+\Phi(Z_r))$.
The element $T-\pd Z_r$ then satisfies the assumptions of the lemma, and the induction applies.
\end{proof}

\begin{lemma} \label{L:invariant-class}
Let $T$ be a cocycle such that $\vartheta(T)=T$ and
\equ{
[\Delta(x),T]\in\pd(I) \qq (x\in\mfg) . \label{inv-class}
}
Then $T=\pd A$ for some $A\in I$.
If $T$ commutes with $\Delta(\gp)$, then $A$ can be chosen to commute with $\gp$ and to satisfy $\Phi(A)=A$.
\end{lemma}

\begin{proof}
Write $T=T_0+T_1$, where $T_0$ is the projection of $T$ onto the subspace of $\mfg$-invariants of $Y\ot Y$ and $T_1$ lies in the sum of the nontrivial irreducible $\mfg$-submodules.
The projections commute with $\pd\ot\id$, $\id\ot\pd$ and, by \eqref{Phi-ad}, with $\vartheta$.
Hence $T_0$ and $T_1$ are cocycles, and $T_0=\pd Z$ for some $Z\in I$ by Lemma~\ref{L:correction}.

Let $N$ be the $\mfg$-module generated by $T_1$. 
It has no trivial submodules and neither has its quotient $N/(N\cap\pd(I))$.
We have $[\Delta(x),T_1]=[\Delta(x),T]$, so by \eqref{inv-class} the class of $T_1$ in this quotient is $\mfg$-invariant.
Hence it is zero, and $T_1\in\pd(I)$. This proves the first assertion.

Suppose that $T$ commutes with $\Delta(\gp)$.
The Lie algebra $\gp$ is reductive in $\mfg$, so $Y$ is a semisimple $\gp$-module.
Replace $A$ by its projection to the $\gp$-invariants and then by $\frac12(A+\Phi(A))$.
These operations do not change $\pd A=T$, since $T$ is fixed by the corresponding operations on $Y\ot Y$.
\end{proof}


\subsection{Existence}

Let $p\ge1$ and let $\K^{(0)}=1,\K^{(1)},\dots,\K^{(p-1)}\in Y$.
We call $M(s)=\sum_{j=0}^{p-1}\K^{(j)}\,s^{-j}$ a \emph{solution of order} $p-1$ if its coefficients commute with $\gp$, are fixed by $\Phi$ and satisfy \eqref{recursion} for $1\le m\le p-1$, and if
\equ{
(1\ot M(s))\,\RT(2s)\,(M(s)\ot1)-\Delta(M(s)) = T\,s^{-p}+O(s^{-p-1}) \label{T-def}
}
for some $T\in Y\ot Y$.
For such $M(s)$ put
\equ{
\phi(y) = \bar b_\zeta(y)\,\K^{(p-1)}-\K^{(p-1)}\,b_\zeta(y) \qq (y\in\gm) . \label{f-def}
}
The next coefficient has to satisfy $\pd\K^{(p)}=T$ and $[\K^{(p)},y]=\phi(y)$.

\begin{lemma} \label{L:defect}
Let $M(s)$ be a solution of order $p-1$.
Then $T$ is a cocycle, it commutes with $\Delta(\gp)$, it satisfies $\vartheta(T)=T$, and
\equ{
\pd \phi(y) = [T,\Delta(y)] \qq (y\in\gm) . \label{key}
}
\end{lemma}

\begin{proof}
Denote by $L(s)$ the product in \eqref{T-def}.
The three factors of $L(s)$ and the series $\Delta(M(s))$ commute with $\Delta(\gp)$, and so does $T$.
The automorphism $\ga$ commutes with $\Theta$, so $\ga\ot\ga$ fixes $\RT(2s)$.
By \eqref{RT1} and $\Phi(M(s))=M(s)$ we have
\[
\vartheta(L(s)) = (1\ot M(s))\,\RT(2s)\,(M(s)\ot1) = L(s) , \qq \vartheta(\Delta(M(s))) = \Delta(M(s)) .
\]
Hence $\vartheta(T)=T$.
If we apply $\varepsilon\ot\id$ to \eqref{T-def}, we obtain $M(s)\,\varepsilon(M(s))=M(s)+O(s^{-p})$.
Hence $\varepsilon(\K^{(j)})=0$ for $1\le j\le p-1$, so that $\varepsilon(M(s))=1$.
Then \eqref{T-def} gives $(\varepsilon\ot\id)\,T=(\id\ot\varepsilon)\,T=0$, that is, $T\in I\ot I$.

To prove the cocycle property, write $R_{ij}=\RT_{ij}(2s)$ and $M_i$ for $M(s)$ in the $i$-th tensor factor.
Replace $\Delta(M(s))$ by $L(s)-T\,s^{-p}$ in $(\Delta\ot\id)\,\Delta(M(s))$ and $(\id\ot\Delta)\,\Delta(M(s))$.
By \eqref{RT3}, modulo $s^{-p-1}$ we have
\aln{
(\Delta\ot\id)\,\Delta(M(s)) &= M_3\,R_{23}\,R_{13}\,M_2\,R_{12}\,M_1-\big(T\ot1+(\Delta\ot\id)\,T\big)\,s^{-p} , \\
(\id\ot\Delta)\,\Delta(M(s)) &= M_3\,R_{23}\,M_2\,R_{13}\,R_{12}\,M_1-\big(1\ot T+(\id\ot\Delta)\,T\big)\,s^{-p} .
}
The products on the right coincide since $M_2$ commutes with $R_{13}$.
Hence $T\ot1+(\Delta\ot\id)\,T=1\ot T+(\id\ot\Delta)\,T$, which is the cocycle condition.

It remains to prove \eqref{key}.
For $y\in\gm$ consider the error in \eqref{K1y},
\equ{
E(s) = (\bar b_\zeta(y)+s\,y)\,M(s)-M(s)\,(b_\zeta(y)+s\,y) = \phi(y)\,s^{1-p} . \label{error}
}
The second equality follows from \eqref{recursion}.
We now compute $\Delta(\bar b_\zeta(y)+s\,y)\,L(s)-L(s)\,\Delta(b_\zeta(y)+s\,y)$.
By \eqref{cop-b},
\[
\Delta(b_\zeta(y)+s\,y) = b_\zeta(y)\ot1+1\ot b_\zeta(y)+s\,\Delta(y)-\om_y .
\]
We move this element through the three factors of $L(s)$ from the right to the left.
The factor $M(s)\ot1$ commutes with $\om_y\in\gp\ot\gm$.
It replaces $(b_\zeta(y)+s\,y)\ot1$ by $(\bar b_\zeta(y)+s\,y)\ot1$ up to the error $E(s)\ot1$.
By \eqref{RT4}, the factor $\RT(2s)$ replaces $-\om_y$ by $(\om_y)_{21}$.
The factor $1\ot M(s)$ commutes with $(\om_y)_{21}\in\gm\ot\gp$.
It replaces $1\ot(b_\zeta(y)+s\,y)$ by $1\ot(\bar b_\zeta(y)+s\,y)$ up to the error $1\ot E(s)$.
The result is
\eqa{
& \Delta(\bar b_\zeta(y)+s\,y)\,L(s)-L(s)\,\Delta(b_\zeta(y)+s\,y) \\
& \qq = (1\ot E(s))\,\RT(2s)\,(M(s)\ot1)+(1\ot M(s))\,\RT(2s)\,(E(s)\ot1) . \label{error-L}
}
The coefficient of $s^{1-p}$ on the right hand side is $1\ot \phi(y)+\phi(y)\ot1$.
On the left hand side substitute $L(s)=\Delta(M(s))+T\,s^{-p}+O(s^{-p-1})$; by \eqref{error}, the coefficient of $s^{1-p}$ is $\Delta(\phi(y))+[\Delta(y),T]$.
This proves \eqref{key}.
\end{proof}

\begin{thm} \label{T:exist}
For every involution $\theta\ne\id$ of $\mfg$ and every $\zeta\in\zg$ there exists a unique universal $K$-matrix for $(\theta,\zeta)$.
\end{thm}

\begin{proof}
Uniqueness is Proposition~\ref{P:unique}. We start with the solution $M(s)=1$ of order $0$.
Let $M(s)$ be a solution of order $p-1$ and let $T$ and $\phi$ be as above.
By Lemma~\ref{L:defect}, $[\Delta(y),T]=-\pd \phi(y)$ for $y\in\gm$ and $[\Delta(x),T]=0$ for $x\in\gp$.
The elements $\phi(y)$ lie in $I$, so condition \eqref{inv-class} holds.
By Lemma~\ref{L:invariant-class} there is an element $A\in I$ which commutes with $\gp$ and satisfies
\[
\pd A = T , \qq \Phi(A) = A .
\]
Consider the linear map $\psi:\gm\to Y$ given by $\psi(y)=\phi(y)-[A,y]$.
Since $y$ is primitive, \eqref{key} gives
\[
\pd \psi(y) = [T,\Delta(y)]-[\pd A,\Delta(y)] = 0 .
\]
Hence $\psi(y)\in\mfg$ by Lemma~\ref{L:primitive}.
The map $\psi$ is $\gp$-equivariant, since $\K^{(p-1)}$, $A$, $C^+$ and $\zeta$ commute with $\gp$.
By \eqref{b-rel} and \eqref{symmetry} we have $\Phi(b_\zeta(y))=-\bar b_\zeta(\ga(y))$.
Together with \eqref{Phi-ad} this gives $\Phi(\phi(y))=\phi(\ga(y))$ and $\Phi(\psi(y))=\psi(\ga(y))$.
On the other hand, $\Phi(\psi(y))=-\ga(\psi(y))$, since $\psi(y)\in\mfg$.
By Lemma~\ref{L:grading}(ii) there is an element $z\in\zg$ such that $\ga(z)=-z$ and $\psi(y)=[z,y]$ for all $y\in\gm$.
Put
\[
\K^{(p)} = A+z .
\]
This element commutes with $\gp$, is fixed by $\Phi$ and satisfies $\pd\K^{(p)}=T$ and $[\K^{(p)},y]=\phi(y)$.
Hence $M(s)+\K^{(p)}\,s^{-p}$ is a solution of order $p$.
By induction we obtain a series which satisfies \eqref{K2}, and it satisfies \eqref{K1} by Proposition~\ref{P:recursion}.
\end{proof}

Theorem~\ref{T:main1} follows from Theorem~\ref{T:exist}, Proposition~\ref{P:props} and Theorem~\ref{T:RE}.


\subsection{Solutions of the coproduct formula}

We now prove Theorem~\ref{T:main2}.
The main step is to show that every solution of \eqref{K2} can be written uniquely as
\[
e^{-x(s)}\,\K_{\zeta(s)}(s)\,e^{-x(s)} , \qq x(s)\in s^{-1}\gm[[s^{-1}]] , \qq \zeta(s)\in\zg[[s^{-1}]] .
\]
The following lemma shows why two such series are sufficient.

\begin{lemma} \label{L:difference}
Let $\F(s)$ and $\F'(s)$ be different solutions of \eqref{K2}, and let $v\,s^{-p}$ be the first nonzero term of $\F'(s)-\F(s)$.
Then $v\in\gm\op\zg$.
\end{lemma}

\begin{proof}
By \eqref{K2}, $v$ is primitive, so $v\in\mfg$.
Let $\F^{(1)}$ be the coefficient of $s^{-1}$ in $\F(s)$.
The restriction on $v$ comes from the next coefficient of $\F'(s)-\F(s)$, which we denote by $X$.
The coefficient of $s^{-1}$ in $\RT(2s)$ is $r=\frac12(\Omega^--\Omega^+)$, and $\pd\F^{(1)}=r$.
Take the coefficient of $s^{-p-1}$ in \eqref{K2} for both series.
This gives
\[
\pd X = v\ot\F^{(1)}+\F^{(1)}\ot v+(1\ot v)\,r+r\,(v\ot1)+\del_{p1}\,v\ot v .
\]
We also have
\[
\pd(v\,\F^{(1)}) = v\ot\F^{(1)}+\F^{(1)}\ot v+\Delta(v)\,r , \qq \pd(v^2) = 2\,v\ot v , \qq \pd J(v) = \tfrac12\,[v\ot1,\Omega] .
\]
Hence the element $A=X-v\,\F^{(1)}-\frac12\,\del_{p1}\,v^2+J(v)$ satisfies
\equ{
\pd A = -[v\ot1,r]+\tfrac12\,[v\ot1,\Omega] = [v\ot1,\Omega^+] . \label{W-cop}
}

We claim that $A=J(x)+A_0$ for some $x\in\mfg$ and $A_0\in U(\mfg)$.
Let $\{x_a\}$ and $\{x^a\}$ be dual bases of $\gp$.
Since $\varepsilon(A)=0$, the antipode axiom and \eqref{W-cop} give
\[
S(A) = -A+\sum_a[v,x_a]\,x^a , \qq S^2(A)-A = -\sum_a[[v,x_a],x^a]\in\mfg .
\]
Suppose that $A$ has loop degree $k\ge1$.
By \eqref{W-cop}, its symbol is a primitive element of $U(\mfg[t])$, so it is equal to $x\,t^k$ for some nonzero $x\in\mfg$.
As $S^2=\tau_{-1/2}$, the symbol of $S^2(A)-A$ is $-\frac{k}2\,x\,t^{k-1}$.
Therefore $k=1$, and the claim follows.

By \eqref{W-cop},
\equ{
\pd A_0 = [v\ot1,\Omega^+]-\tfrac12\,[x\ot1,\Omega] . \label{u-cop}
}
The left hand side is symmetric under the exchange of the tensor factors, since $U(\mfg)$ is cocommutative.
Let $v^+$ and $x^+$ be the components of $v$ and $x$ in $\gp$.
The component of \eqref{u-cop} in $\gm\ot\gm$ is $-\frac12[x^+\ot1,\Omega^-]$.
This tensor is antisymmetric because $\Omega^-$ commutes with $\Delta(x^+)$.
Hence it is zero, so that $x^+$ commutes with $\gm$.
As $[\gm,\gm]=\gp$, it is central in $\mfg$, and $x^+=0$.
The component of \eqref{u-cop} in $\gp\ot\gp$ is therefore $[v^+\ot1,\Omega^+]$.
It is also antisymmetric, and so it is zero.
Thus $v^+\in\zg$.
\end{proof}

\begin{proof}[Proof of Theorem~\ref{T:main2}]
(i) First we show that the series \eqref{all-sol} are solutions of \eqref{K2}.
By induction, the coefficients of $\K_\zeta(s)$ are polynomials in $\zeta$.
Indeed, $\K^{(p)}$ is the unique solution of the linear equations $\pd\K^{(p)}=T$ and $[\K^{(p)},y]=\phi(y)$, whose right hand sides depend polynomially on $\zeta$.
The left hand sides do not depend on $\zeta$.
Since $\zeta$ does not appear in \eqref{K2}, the series $\K_{\zeta(s)}(s)$ satisfies \eqref{K2} for every $\zeta(s)\in\zg[[s^{-1}]]$.

Now let $\F(s)$ be a solution of \eqref{K2}, let $x(s)\in s^{-1}\gm[[s^{-1}]]$, and put $g=e^{-x(s)}$.
Then $\Theta(g)=g^{-1}$ and $\Delta(g)=g\ot g$.
By \eqref{R1}, $\mc{R}(-2s)$ commutes with $g\ot g$.
Apply $\Theta\ot\id$. We find that $\RT(2s)$ commutes with $g^{-1}\ot g$, that is,
\[
(g\ot1)\,\RT(2s)\,(1\ot g) = (1\ot g)\,\RT(2s)\,(g\ot1) .
\]
It follows that
\aln{
\Delta(g\,\F(s)\,g) &= (g\ot g)\,(1\ot\F(s))\,\RT(2s)\,(\F(s)\ot1)\,(g\ot g) \\
&= (1\ot g\,\F(s))\,(g\ot1)\,\RT(2s)\,(1\ot g)\,(\F(s)\,g\ot1) \\
&= (1\ot g\,\F(s)\,g)\,\RT(2s)\,(g\,\F(s)\,g\ot1) .
}
So $g\,\F(s)\,g$ is a solution of \eqref{K2}.

Conversely, let $\F(s)$ be a solution of \eqref{K2}.
By \eqref{K-first}, a change of the coefficient of $s^{-p}$ in $x(s)$ by $x_p\in\gm$ and of the coefficient of $s^{1-p}$ in $\zeta(s)$ by $\zeta_p\in\zg$ adds $-2\,(x_p+\zeta_p)\,s^{-p}$ to the series \eqref{all-sol}, up to terms of higher order.
By Lemma~\ref{L:difference}, we can therefore choose the coefficients of $x(s)$ and $\zeta(s)$ successively for $p=1,2,\dots$ in such a way that \eqref{all-sol} is equal to $\F(s)$.
At each step $x_p$ and $\zeta_p$ are uniquely determined.

(ii) The shift $\tau_a$ fixes $\mfg$.
By \eqref{K-trans}, if we apply $\tau_a$ to \eqref{all-sol} and replace $s$ by $s-a$, we obtain the series \eqref{all-sol} for $x(s-a)$ and $\zeta(s-a)$.
By the uniqueness in part (i), the solution is covariant if and only if $x(s-a)=x(s)$ and $\zeta(s-a)=\zeta(s)$ for all $a\in\C$.
This means that $x(s)=0$ and that $\zeta(s)$ is constant.

(iii) By Proposition~\ref{P:props}, $\tS$ maps the series \eqref{all-sol} to the one for $-x(s)$ and $-\zeta(s)$.
Hence the solution is fixed by $\tS$ if and only if $x(s)=0$ and $\zeta(s)=0$.
\end{proof}

\begin{remark} \label{R:id}
The construction applies also to $\theta=\id$.
In this case $\gp=\mfg$, $\zeta=0$, $\Theta=\si$, and condition \eqref{K1} says that $\K(s)$ commutes with $\mfg$.
We obtain a unique series $\K(s)$ with $\mfg$-invariant coefficients which satisfies \eqref{K2}.
Its first coefficient is $-\frac14\,C$, and it satisfies \eqref{RE}.
It is also the unique solution of \eqref{K2} fixed by $\tS$, since a primitive element fixed by $\tS$ is zero.
Here $U(\mfg)$ takes the place of $\B_\zeta$.
We do not consider the larger twisted Yangian for $\theta=\id$ given in \cite[Thm.~B]{Lu26b}; see also \cite[Thm.~5.6]{BR17} for $\operatorname{rank}\mfg\ge2$.
\end{remark}


\section{Action on finite-dimensional modules} \label{sec:modules}

Let $(V,\rho_V)$ be a finite-dimensional $Y$-module.
We study the operators $K_V(s)=\rho_V(\K_\zeta(s))$.


\subsection{Rationality}

We regard $V(s)$ as a module over $\C((s^{-1}))$.
The following proposition shows that its restriction to the twisted Yangian has no new endomorphisms.
For irreducible modules over quantum affine algebras a stronger property, the generic irreducibility of the restrictions, is proved in \cite[Thm.~3]{AV25a}.

\begin{prop} \label{P:commutant}
We have $\End_{\B_\zeta}(V(s))=\End_Y(V)\ot\C((s^{-1}))$.
That is, an element $X\in\End(V)((s^{-1}))$ commutes with $\rho_V(\tau_s(b))$ for all $b\in\B_\zeta$ if and only if its coefficients commute with the action of $Y$.
\end{prop}

\begin{proof}
If $X$ has coefficients in $\End_Y(V)$, then it commutes with $\rho_V(\tau_s(b))$.
To prove the converse, we may multiply $X$ by a power of $s$ and assume that $X=\sum_{k\ge0}X_k\,s^{-k}$.
We omit $\rho_V$ from the notation. The coefficients of $X$ commute with $\gp$, and
\[
[X_0,y] = 0 , \qq [X_1,y]+[X_0,b_\zeta(y)] = 0 \qq (y\in\gm) .
\]
Hence $X_0$ commutes with $\mfg$, and $[X_0,b_\zeta(y)]=[X_0,J(y)]$ by \eqref{b}.
The map
\[
\del:\mfg\to\End(V) , \qq \del(x) = [X_0,J(x)] ,
\]
is $\mfg$-equivariant, and $\del(y)=[y,X_1]$ for $y\in\gm$.
For $y,y'\in\gm$ this gives
\[
\del([y,y']) = [y,\del(y')] = [y,[y',X_1]] , \qq \del([y',y]) = [y',[y,X_1]] .
\]
Subtract the second relation from the first.
We obtain $2\,\del([y,y'])=[[y,y'],X_1]=0$, since $[y,y']\in\gp$.
As $[\gm,\gm]=\gp\ne0$, the kernel of $\del$ is a nonzero ideal of $\mfg$, so $\del=0$.
Therefore $X_0\in\End_Y(V)$. Now apply the same argument to $s\,(X-X_0)$ and continue by induction.
\end{proof}

The next two statements assume that $\End_Y(V)=\C$. By Schur's lemma, this holds for irreducible $V$.
Proposition~\ref{P:rational} is the analogue of \cite[Lem.~5.1.1 and Thm.~5.1.2]{AV25a}.

\begin{prop} \label{P:rational}
Suppose that $\End_Y(V)=\C$.
Then
\equ{
K_V(s) = f(s)\,D(s) , \label{fD}
}
where $D(s)\in\End(V)\ot\C(s)$, $D(\infty)=1$ and $f(s)\in1+s^{-1}\C[[s^{-1}]]$.
Every rational solution $X(s)$ of the intertwining relation \eqref{KV} is of the form $g(s)\,D(s)$ with $g(s)\in\C(s)$.
\end{prop}

\begin{proof}
If $X(s)$ is a solution over $\C((s^{-1}))$, then Proposition~\ref{P:commutant} applies to $K_V(s)^{-1}X(s)$.
Hence the solutions form a one-dimensional space over $\C((s^{-1}))$.
They are given by a finite system of linear equations with coefficients in $\C(s)$, so the solutions over $\C(s)$ form a one-dimensional space over $\C(s)$.
Let $X(s)=g(s)\,K_V(s)$ be a nonzero rational solution, and let $g_0\,s^k$ be the leading term of $g(s)\in\C((s^{-1}))$.
Then $D(s)=g_0^{-1}s^{-k}X(s)$ has the required properties.
\end{proof}

The matrix $D(s)$ is unique up to a rational scalar factor with value $1$ at infinity.
In \eqref{RE} the scalars $f(s_1)$ and $f(s_2)$ cancel.
Hence for irreducible $V$ and $W$ the matrices $D_V(s_1)$ and $D_W(s_2)$ satisfy the reflection equation with rational $R$-matrices.
Only the product $f(s)\,D(s)$ is determined by $\K_\zeta(s)$, so the series $f(s)$ is defined up to a rational factor.
We now describe it.

\begin{thm} \label{T:scalar}
Suppose that $\End_Y(V)=\C$ and let $f(s)$ be the series in \eqref{fD}.
Then $f(s+\frac12)/f(s)$ is a rational function.
There are complex numbers $\al_1,\dots,\al_n$ and $\bet_1,\dots,\bet_n$ with $\sum_i\al_i=\sum_i\bet_i$ such that $f(s)$ is the asymptotic expansion of
\equ{
\prod_{i=1}^n\frac{\Gamma(2s+\al_i)}{\Gamma(2s+\bet_i)} \label{Gamma}
}
as $s\to\infty$ in any sector $|\arg s|\le\pi-\eps$, $\eps>0$.
\end{thm}

\begin{proof}
First we reduce the theorem to irreducible modules. Let $W\subseteq V$ be an irreducible submodule.
The operator $K_V(s)$ preserves $W$ and restricts to $K_W(s)$.
Hence $D(s)$ preserves $W$, and by Proposition~\ref{P:rational} its restriction to $W$ is a rational multiple of the corresponding matrix for $W$.
So the series $f(s)$ for $V$ and $W$ differ by a rational factor, and we may assume that $V$ is irreducible.

We use the crossing relation \eqref{crossing}.
It relates the scalar factors for $\zeta$ at $s$ and for $-\zeta$ at $s-\frac14$.
If we apply it twice, we return to $\zeta$ and obtain a relation between $f(s)$ and $f(s-\frac12)$.
First we recall the corresponding property of the $R$-matrix.
For irreducible modules $U$ and $V$ we have
\[
R_{U,V}(u) := (\rho_U\ot\rho_V)(\mc{R}(u)) = \varrho_{U,V}(u)\,R^{\rm rat}_{U,V}(u) ,
\]
where $R^{\rm rat}_{U,V}(u)$ is rational with value $1$ at infinity and $\varrho_{U,V}(u)\in1+u^{-1}\C[[u^{-1}]]$, see \cite[Thm.~3.10]{GRW19}, and \cite[Thm.~4]{Dr85} for $U=V$.
Let $U^*$ be the dual module with the action $\rho_U(S(\cdot))^t$, where $t$ denotes transposition. 
By Lemma~\ref{L:R},
\equ{
R_{U^*,V}(u) = \big(R_{U,V}(u)^{-1}\big)^{t_1} . \label{R-dual}
}
By Lemma~\ref{L:autos}, $S^2=\tau_{-1/2}$, so $U^{**}=U(-\frac12)$.
Apply \eqref{R-dual} to $U^*$ and then to $U$.
This gives
\[
R_{U,V}(u-\tfrac12) = \Big(\big((R_{U,V}(u)^{-1})^{t_1}\big)^{-1}\Big)^{t_1} .
\]
The right hand side is $\varrho_{U,V}(u)$ times a rational matrix with value $1$ at infinity.
Hence
\equ{
\varrho_{U,V}(u-\tfrac12)\,\varrho_{U,V}(u)^{-1}\in\C(u) . \label{rho-shift}
}

Now let $U=(V^*)^\Theta$, that is, $\rho_U(X)=\rho_V(S(\Theta(X)))^t$ for $X\in Y$.
This module is irreducible.
Since $\RT(2s)=(\Theta\ot\id)(\mc{R}(-2s))$, we have
\[
(\rho_V\,S\ot\rho_V)(\RT(2s)) = R_{U,V}(-2s)^{t_1} .
\]
Apply $\rho_V$ to \eqref{crossing}.
Write $f_\zeta(s)$ and $f_{-\zeta}(s)$ for the scalar factors in \eqref{fD} for the parameters $\zeta$ and $-\zeta$, and $\varrho(u)=\varrho_{U,V}(u)$.
Put $\sum_iA_i(s)\ot B_i(s)=R^{\rm rat}_{U,V}(-2s)^{t_1}$. The value of this matrix at infinity is $1$.
Then the left hand side of \eqref{crossing} acts as the scalar series $f_\zeta(s)\,\varrho(-2s)$ times the rational matrix $\sum_iA_i(s)\,D_\zeta(s)\,B_i(s)$, which also has the value $1$ at infinity and is therefore invertible. Hence
\equ{
f_\zeta(s)\,f_{-\zeta}(s-\tfrac14)\,\varrho(-2s)\in\C(s) . \label{f-cross}
}
In the same relation exchange $\zeta$ and $-\zeta$ and replace $s$ by $s-\frac14$.
This gives
\[
f_{-\zeta}(s-\tfrac14)\,f_\zeta(s-\tfrac12)\,\varrho(-2s+\tfrac12)\in\C(s) .
\]
Divide the first relation by the second one and use \eqref{rho-shift}.
This shows that $f_\zeta(s)/f_\zeta(s-\frac12)$ is rational.

Since $f(s)\in1+s^{-1}\C[[s^{-1}]]$, we have $f(s+\frac12)/f(s)=1+O(s^{-2})$.
Therefore
\[
\frac{f(s+\frac12)}{f(s)} = \prod_{i=1}^n\frac{2s+\al_i}{2s+\bet_i} , \qq \sum_i\al_i = \sum_i\bet_i .
\]
The asymptotic expansion of \eqref{Gamma} satisfies the same equation and has constant term $1$ by Stirling's formula.
A solution in $1+s^{-1}\C[[s^{-1}]]$ is unique, because $g(s+\frac12)=g(s)$ implies that $g(s)$ is constant.
\end{proof}

Theorem~\ref{T:main3} follows from Proposition~\ref{P:rational} and Theorem~\ref{T:scalar}.
In particular, $K_V(s)$ is the asymptotic expansion of a meromorphic function of $s$.


\subsection{Defining modules} \label{sec:defining}

Let $\mfg\subset\End(V)$ be one of the matrix Lie algebras $\mfsl_N$, $\mfso_N$, $\mfsp_N$, assumed simple, and let $V=\C^N$.
The $\mfg$-module $V$ extends to a $Y$-module on which $J(x)=0$ for all $x\in\mfg$; see \cite[Prop.~3.1]{GRW19} for $\mfso_N$ and $\mfsp_N$.
For $\mfsl_N$ this follows from the existence of Drinfeld's evaluation homomorphism $Y\to U(\mfsl_N)$.
Indeed, $\End(V)$ contains the adjoint module once, so $J(x)$ acts as a multiple of $x$, and a shift removes it.
Let $V=\bigoplus_iV_i$ be the decomposition into irreducible $\gp$-modules, and let $d_i$ be the eigenvalue of $\zeta+\frac14\,C^+$ on $V_i$.

\begin{prop} \label{P:defining}
Suppose that the $\gp$-modules $V_i$ are pairwise non-isomorphic.
Then $D(s)$ acts on $V_i$ by a scalar $D_i(s)$, and
\equ{
\frac{D_i(s)}{D_j(s)} = \frac{s-d_i+d_j}{s+d_i-d_j} \label{ratio}
}
whenever $\gm\,V_j$ has a nonzero component in $V_i$.
\end{prop}

\begin{proof}
The first assertion follows from Schur's lemma, since $D(s)$ commutes with $\gp$.
By \eqref{b}, on $V$ we~have
\[
b_\zeta(y) = \big[\zeta+\tfrac14\,C^+,y\big] , \qq \bar b_\zeta(y) = -\big[\zeta+\tfrac14\,C^+,y\big] .
\]
The component $V_j\to V_i$ of \eqref{K1y} therefore gives $(s-d_i+d_j)\,D_j(s)=(s+d_i-d_j)\,D_i(s)$.
\end{proof}

We apply the proposition to all involutions $\theta\ne\id$.
By Proposition~\ref{P:props}, we may replace $\theta$ by a conjugate under an automorphism of $\mfg$ which preserves $V$ or maps it to its dual as a $\mfg$-module.
If $V$ is irreducible over $\gp$, then we may take $D(s)=1$.
This happens for the pairs $(\mfsl_N,\mfso_N)$, $N\ge3$, and $(\mfsl_N,\mfsp_N)$, and for two further classes of involutions of $\mfso_8$, which are obtained by triality from the pairs with $\gp=\mfso_7$ and $\gp=\mfso_3\op\mfso_5$ and for which $V$ is the spin module of $\mfso_7$ or the tensor product of the spin modules of $\mfso_3$ and $\mfso_5$.
If $V$ is reducible over $\gp$, then by the classification of involutions \cite[Ch.~X]{He78} we obtain the pairs in Table~\ref{Tab}.

\begin{table}[ht]
\begin{tabular}{@{}lllll@{}}
\toprule
Type & $\mfg$ & $\gp$ & $V$ & $d$ \\
\midrule
AIII & $\mfsl_{p+q}$ & $\mf{s}(\mfgl_p\op\mfgl_q)$ & $\C^p\op\C^q$ & $\frac{p-q}{8(p+q)}+2c$ \\[3pt]
BDI & $\mfso_{p+q}$, \ $p,q\ne2$ & $\mfso_p\op\mfso_q$ & $\C^p\op\C^q$ & $\frac{p-q}{8(p+q-2)}$ \\[3pt]
BDI & $\mfso_{2+m}$, \ $m\ne2$ & $\mfso_2\op\mfso_m$ & $\C^m\op L_+\op L_-$ & see \eqref{D3} \\[3pt]
CII & $\mfsp_{2p+2q}$ & $\mfsp_{2p}\op\mfsp_{2q}$ & $\C^{2p}\op\C^{2q}$ & $\frac{p-q}{8(p+q+1)}$ \\[3pt]
CI, DIII & $\mfsp_{2n}$, $\mfso_{2n}$ & $\mfgl_n$ & $\C^n\op(\C^n)^*$ & $2c$ \\
\bottomrule
\end{tabular}
\medskip
\caption{Reducible restrictions of the defining modules. For $V=V_1\op V_2$ we put $d=d_1-d_2$. For AIII, $2c$ is the difference of the eigenvalues of $\zeta$ on $\C^p$ and $\C^q$. For CI and DIII, $\zeta$ acts by $c$ on $\C^n$ and by $-c$ on $(\C^n)^*$.}
\label{Tab}
\end{table}

The Casimir eigenvalues are computed with $\ka(x,y)=k\,\tr(xy)$, where $k=2N$, $N-2$, $N+2$ for $\mfsl_N$, $\mfso_N$, $\mfsp_N$, respectively.
For $V=V_1\op V_2$ of types AIII, BDI and CII, the eigenvalue of $C^+$ on a summand of dimension $n$ is
\[
\frac{n-1/N}{2N} , \qq \frac{n-1}{2(N-2)} , \qq \frac{n+1}{2(N+2)} ,
\]
respectively. If $V=V_1\op V_2$, we may take
\equ{
D(s) = \begin{pmatrix} \dfrac{s-d}{s+d} & 0 \\ 0 & 1 \end{pmatrix} , \qq d = d_1-d_2 . \label{D2}
}
For $\gp=\mfso_2\op\mfso_m$ let $V=\C^m\op L_+\op L_-$, where $L_\pm$ are the weight lines of $\mfso_2$ on which $\zeta$ acts by $\pm c$.
The eigenvalue of $C^+$ is $\frac{m-1}{2m}$ on $\C^m$ and $\frac1{2m}$ on $L_\pm$.
The space $\gm$ connects each of the lines $L_\pm$ with $\C^m$.
Then we may take
\equ{
D(s) = \diag\Big(1,\ \frac{s-d_+}{s+d_+},\ \frac{s-d_-}{s+d_-}\Big) , \qq d_\pm = \frac{2-m}{8m}\pm c . \label{D3}
}

For $\zeta=0$ the matrices \eqref{D2} are, up to normalisation, rescaling of the spectral parameter and the matrix which implements $\Theta$, the rational $K$-matrices of \cite{DMS01,Ma02}.
The one-parameter families of types AIII, CI and DIII appear also in \cite{MS03}.
For $m\ge3$ the matrices \eqref{D3} agree in the same sense with those of \cite[Lem.~5.4]{GRW17}.


\subsection{The defining module of \texorpdfstring{$\mfsl_2$}{sl2}} \label{sec:sl2}

In the smallest example the scalar factor can be found directly from \eqref{K2}.
The calculation also shows that this factor is not rational for any $\zeta$.

Let $\mfg=\mfsl_2$ with $[h,e]=2e$, $[h,f]=-2f$, $[e,f]=h$, and let $\theta(h)=h$, $\theta(e)=-e$, $\theta(f)=-f$.
Then $\gp=\C h$ and $\zeta=c\,h$ with $c\in\C$.
We denote by $L$ the $Y$-module $\C^2$ on which $J(x)=0$.
Then $J(x)$ acts on $L(a)$ as $a\,x$.
The $R$-matrix on $L\ot L$ depends on $4u$, see \eqref{R00} below.
We therefore write the scalar factor as a series in $4s$.

\begin{thm} \label{T:sl2}
The universal $K$-matrix acts on $L$ by
\[
K_L(s) = \chi(4s)\,\Big(1-\frac{2c}s\,h\Big) ,
\]
where $\chi(4s)$ is the asymptotic expansion of
\equ{
\frac{\Gamma(2s+4c)\,\Gamma(2s-4c)\,\Gamma(2s+\frac14)\,\Gamma(2s+\frac34)}
{\Gamma(2s)^2\,\Gamma(2s+\frac12+4c)\,\Gamma(2s+\frac12-4c)} . \label{chi}
}
The series $\chi(4s)$ is not the expansion of a rational function for any $c\in\C$.
\end{thm}

\begin{proof}
Put $\la=4s$ and $\mu=8c$.
By Proposition~\ref{P:defining} with $d=2c$, the operator $K_L(s)$ is a scalar multiple of $1-\frac\mu\la\,h$.
This defines $\chi(\la)$.
By \eqref{K-trans},
\[
K_L(s) = \chi(\la)\,\Big(1-\frac\mu\la\,h\Big) , \qq
K_{L(1/4)}(s) = \chi(\la+1)\,\Big(1-\frac\mu{\la+1}\,h\Big) .
\]
We evaluate \eqref{KVW} on a trivial submodule of $L(\tfrac14)\ot L$.
Let $e_1,e_2$ be the standard basis of $\C^2$ and put $v_\pm=e_1\ot e_2\pm e_2\ot e_1$.
Let $\ms{P}$ be the flip.
On $\C^2\ot\C^2$ we have $\Omega=\frac14\ms{P}-\frac18$.
By \eqref{Hopf},
\[
\Delta(J(x))\,v_- = (a-b-\tfrac14)\,(x\ot1)\,v_- \qu\text{on } L(a)\ot L(b) .
\]
Hence $v_-$ spans a trivial submodule of $L(\tfrac14)\ot L$.

First we find the $R$-matrix.
The operator $R(u)=(\rho_L\ot\rho_L)(\mc{R}(u))$ commutes with $\mfsl_2$, and \eqref{R1} with $a=J(x)$ gives
\equ{
R(u) = \varrho(4u)\,\Big(1+\frac{\ms{P}}{4u}\Big) , \qq \varrho(\nu)\in1+\nu^{-1}\C[[\nu^{-1}]] . \label{R00}
}
Apply the first relation in \eqref{R2} to $v_-\ot v\in L(\tfrac14)\ot L\ot L$ and put $\nu=4u$.
The left hand side acts as the identity.
Since $\ms{P}_{13}\,\ms{P}_{23}=\ms{P}_{23}\,\ms{P}_{12}$ and $\ms{P}_{13}+\ms{P}_{23}$ acts on $v_-\ot v$ as the identity, we obtain
\equ{
\varrho(\nu+1)\,\varrho(\nu) = \frac{\nu+1}{\nu+2} , \qq
\frac{\varrho(\nu+2)}{\varrho(\nu)} = \frac{(\nu+2)^2}{(\nu+1)(\nu+3)} . \label{rho}
}

Now apply \eqref{KVW} to $v_-\in L(\tfrac14)\ot L$.
The left hand side is $v_-$.
The action of $\Theta$ on $\C^2$ is implemented by $h$, that is, $\rho_{L(a)}\,\Theta=\Ad_h\,\rho_{L(-a)}$.
Hence $\RT(2s)$ acts by
\[
\varrho(-2\la-1)\,\Big(1-\frac{(h\ot1)\,\ms{P}\,(h\ot1)}{2\la+1}\Big) .
\]
We have $(h\ot1)\,v_\pm=v_\mp$, $(1\ot h)\,v_\pm=-v_\mp$ and $(h\ot1)\,\ms{P}\,(h\ot1)\,v_\pm=\mp v_\pm$.
Therefore the three factors in \eqref{KVW} give, up to the product of scalars $\chi(\la)\,\varrho(-2\la-1)\,\chi(\la+1)$,
\[
v_- \mapsto v_--\frac\mu{\la+1}\,v_+
\mapsto \frac{2\la}{2\la+1}\,v_--\frac{2\mu}{2\la+1}\,v_+ \mapsto \frac{2\,(\la^2-\mu^2)}{\la\,(2\la+1)}\,v_- .
\]
Thus
\[
\chi(\la+1)\,\chi(\la)\,\varrho(-2\la-1) = \frac{\la\,(2\la+1)}{2\,(\la^2-\mu^2)} .
\]
Divide this relation with $\la$ replaced by $\la+1$ by the relation itself, and use \eqref{rho} with $\nu=-2\la-3$.
This gives
\equ{
\frac{\chi(\la+2)}{\chi(\la)} = \frac{(\la^2-\mu^2)\,(\la+\frac12)\,(\la+\frac32)}{\la^2\,\big((\la+1)^2-\mu^2\big)} . \label{chi-eq}
}
The expansion of \eqref{chi} satisfies this equation and has constant term $1$.
As in the proof of Theorem~\ref{T:scalar}, such a solution is unique.

Suppose that $\chi(\la)$ is rational.
Then for every class in $\C/2\Z$ the sum of the orders of the function in \eqref{chi-eq} at the points of this class is zero.
The double pole at $\la=0$ can only be compensated by the zeros at $\pm\mu$, so $\mu\in2\Z$.
Then all zeros and poles are integers except the zeros at $-\frac12$ and $-\frac32$, a contradiction.
This argument counts zeros and poles before cancellation, so it applies to all $\mu$.
\end{proof}

By \eqref{K-first}, the coefficient of $s^{-1}$ in $K_L(s)$ is $\frac1{32}-2c\,h$.
This agrees with the theorem, because $\chi(4s)=1+\frac1{32}s^{-1}+O(s^{-2})$.


\bigskip
{\noindent \bf Acknowledgements.}
This research has been carried out in the framework of the ``Universities' Excellence Initiative'' programme by the Ministry of Education, Science and Sports of the Republic of Lithuania under the agreement with the Research Council of Lithuania (project No.~S-A-UEI-23-6).
AI tools were used in preparing this manuscript, including work on some of the proofs, computer checks and proofreading. 
The author has verified the content and takes full responsibility for it.


\nc{\arxiv}[1]{\href{https://arxiv.org/abs/#1}{\tt arXiv:\nolinkurl{#1}}}
\nc\doi[1]{\href{https://doi.org/#1}{doi:#1}}

\end{document}